\documentclass[12pt]{amsart}
\usepackage[margin=1in]{geometry}
\usepackage{amsmath,amssymb,amsthm,mathtools}
\usepackage{tikz, enumerate}
\usepackage[hidelinks]{hyperref}
\hypersetup{pdftitle={Sharp Lipschitz retraction constants for hyperspaces of convex sets},
  pdfauthor={Leonid V. Kovalev}}

\newtheorem{theorem}{Theorem}[section]
\newtheorem{proposition}[theorem]{Proposition}
\newtheorem{lemma}[theorem]{Lemma}
\numberwithin{equation}{section}

\newcommand{\HH}{\mathcal{H}}
\newcommand{\KK}{\mathcal{K}}
\newcommand{\EE}{\mathbb{E}}
\newcommand{\dH}{d_{\mathrm H}}
\newcommand{\inner}[2]{\langle #1,#2\rangle}
\newcommand{\cconv}{\overline{\operatorname{conv}}}
\DeclareMathOperator{\Lip}{Lip}
\DeclareMathOperator{\dist}{dist}

\title[Sharp Lipschitz retraction constants for convex hyperspaces]
{Sharp Lipschitz retraction constants\\ for hyperspaces of convex sets}

\author{Leonid V. Kovalev}
\address{215 Carnegie, Department of Mathematics, Syracuse University,
Syracuse, NY 13244, USA}
\email{lvkovale@syr.edu}



\begin{document}
\begin{abstract}
Let $\HH(C)$ be the Hausdorff hyperspace of nonempty bounded closed convex subsets of a nonempty closed convex set $C$ in a real Banach space. We prove that $2e$ is the sharp universal absolute Lipschitz retract constant of $\HH(C)$. A compact convex subset of a separable reflexive Banach space attains it. For Hilbert spaces the sharp bound is $\sqrt{8e}$, attained for every closed convex set of infinite affine dimension. For compact convex values the constant is below $14$ in separable Banach spaces and can be infinite in nonseparable ones.
\end{abstract}
\maketitle

\section{Introduction}
\label{sec-intro}

For a nonempty closed convex subset $C$ of a real Banach space $X$, let $\HH(C)$ be the family of nonempty bounded closed convex subsets of $C$, equipped with the Hausdorff distance $\dH$. For $L\ge1$ we call $\HH(C)$ an absolute $L$-Lipschitz retract if every isometric copy of $\HH(C)$ admits an $L$-Lipschitz retraction from its ambient metric space. Equivalently, every $1$-Lipschitz map from a subset of any metric space into $\HH(C)$ has an $L$-Lipschitz extension \cite[\S1.1]{BL}. The infimum of such $L$ is the absolute Lipschitz retract constant of $\HH(C)$, which we denote by $\Lambda_{\HH}(C)$.

Isbell obtained an absolute uniform retraction for $\HH(X)$ by integrating nested convex hulls \cite[Lemma~3.2]{Isbell}. Lindenstrauss observed that this gives $\Lambda_{\HH}(X)\le 12$ \cite{Lindenstrauss,PY}. Przes{\l}awski and Yost proved $\Lambda_{\HH}(C)\le8$ for every closed convex $C$ \cite[Theorem~7]{PY}, and asked whether $8$ can be improved further. We obtain the sharp upper bounds in the classes of all Banach spaces ($2e=5.43\dots$) and Hilbert spaces ($\sqrt{8e}=4.66\dots$).

\begin{theorem}\label{thm-banach}
For every nonempty closed convex subset $C$ of a real Banach space, $\HH(C)$ is an absolute $2e$-Lipschitz retract. Moreover, there exist a separable reflexive Banach space $X$ and a compact convex subset $C\subset X$ such that $\Lambda_{\HH}(C)=\Lambda_{\HH}(X)=2e$.
\end{theorem}

\begin{theorem}\label{thm-hilbert}
For every nonempty closed convex subset $C$ of a real Hilbert space, $\HH(C)$ is an absolute $\sqrt{8e}$-Lipschitz retract. Moreover, $\Lambda_{\HH}(C)=\sqrt{8e}$ whenever the affine span of $C$ is infinite-dimensional.
\end{theorem}

The hyperspace $\KK(C)$ of nonempty norm-compact convex subsets of $C$ coincides with $\HH(C)$ when $C$ is compact or finite-dimensional, but in general it behaves differently. Write $\Lambda_{\KK}(C)$ for its absolute Lipschitz retract constant, with $\Lambda_{\KK}(C)=\infty$ when there is no finite constant. In Section~\ref{sec-compact} we show that $\Lambda_{\KK}(C)<14$ for separable $C$ (Theorem~\ref{thm-compact-sep}), and that $\Lambda_{\KK}(C)=\infty$ when $C$ is the unit ball of a certain nonseparable Banach space.

The Banach upper bound (Section~\ref{sec-banachupper}) comes from a small modification of Isbell's construction. For the Hilbert bound we reduce extension to an inequality on finite trees (Section~\ref{sec-trees}) and then prove that inequality with the constant $\sqrt{8e}$ in Section~\ref{sec-hilbertupper}. Both sharpness examples are based on the same family of trees (Section~\ref{sec-sharp}), and Section~\ref{sec-consequences} maps them to closed convex sets. The Banach example is singleton-valued, whereas the Hilbert example is polytope-valued.

Several natural questions remain unanswered here:
\begin{enumerate}[(a)]
\item Is $\Lambda_{\HH}(X)\ge2$ for every infinite-dimensional Banach space? This was asked by Prze\-s{\l}aw\-ski and Yost, who proved this bound for classical Banach spaces in~\cite[Proposition~11]{PY}.  
\item What is the value of $\Lambda_{\HH}$ for Euclidean spaces $\ell_2^d$ with  $d\ge 2$? 
\item Is $\Lambda_{\KK}(C) \le 2e$ for every nonempty separable closed convex set in a Banach space? If not, what is the sharp upper bound?
\item What is the value of $\Lambda_{\KK}(\ell_2)$? 
\end{enumerate}

\section{The upper bound of Theorem~\ref{thm-banach}}
\label{sec-banachupper}

Let $C$ be a nonempty closed convex subset of a real Banach space $X$.
The \emph{support function} of a nonempty bounded set $K\subset X$ is $h_K(\xi)=\sup_{x\in K}\xi(x)$ for $\xi\in B_{X^*}$, where $B_{X^*}$ is the closed unit ball of the dual space $X^*$. The map $K\mapsto h_K$ identifies $\HH(C)$ with a closed convex subset of $\ell_\infty(B_{X^*})$, with
$\dH(K,L)=\|h_K-h_L\|_\infty$ for all $K,L\in\HH(C)$. See the proof of \cite[Theorem~1.7]{BL}, and \cite{Hormander,Radstrom} for the original sources. In particular, $\HH(C)$ is complete.

Let $f:D\to\HH(C)$ be $1$-Lipschitz on a nonempty subset $D$ of a metric space $(M,d)$. Since $f$ extends to $\overline D$ by completeness of $\HH(C)$, we may assume $D$ is closed. Write $\delta_x=\dist(x,D)$. For $x\notin D$ and $t>0$ let $D_x(t)=\{a\in D : d(x,a)\le (2e^t-1)\delta_x\}$ and  
\[
 K_x(t)=\cconv\bigcup_{a\in D_x(t)} f(a),
\]
where $\cconv$ denotes the closed convex hull.
These hulls are nonempty and increase with $t$. For $0<u\le v$ choose $\varepsilon>0$ so that $\varepsilon< (2e^u-2)\delta_x$ and choose $a_0\in D$ so that $d(x,a_0)<\delta_x+\varepsilon$. Then $a_0\in D_x(u)$ and therefore $f(a_0)\subset K_x(u)$. For every $a\in D_x(v)$ we have 
\[\dH(f(a), f(a_0))\le d(a,a_0)\le (2e^v-1)\delta_x + \delta_x+\varepsilon = 2e^v \delta_x + \varepsilon.\]
Thus $K_x(v)$ is bounded, and since $\varepsilon$ can be arbitrarily small, we obtain 
\begin{equation} \label{eq-osc}
 0\le h_{K_x(v)}-h_{K_x(u)}\le 2e^v\delta_x .
\end{equation}

Define $F=f$ on $D$. Elsewhere define $F(x)$ by integrating the hulls $K_x(t)$ over $0<t<1$, following the proof of \cite[Lemma~3.2]{Isbell}. In terms of support functions, 
\begin{equation} \label{eq-banachmean}
 h_{F(x)}(\xi)=\int_0^1 h_{K_x(t)}(\xi)\,dt\qquad(\xi\in B_{X^*}).
\end{equation}
For each $\xi\in B_{X^*}$ the function $t\mapsto h_{K_x(t)}(\xi)$ is increasing, and by \eqref{eq-osc} its oscillation on $(0,1]$ is at most $2e\delta_x$. Hence the Riemann sums of $t\mapsto h_{K_x(t)}$ converge to the integral uniformly in $\xi$, with error at most $2e\delta_x$ times the mesh. Each sum is a convex combination of support functions of sets in $\HH(C)$, so the limit lies in the closed convex image of $\HH(C)$ and represents a member of $\HH(C)$.

Given $x,y\notin D$, put $d_0=d(x,y)$ and $s=\log(1+d_0/\delta_x)$. If $a\in D_y(t)$, then $d(y,a)\le(2e^t-1)\delta_y\le (2e^t-1)(\delta_x + d_0)$, which implies
\[
 d(x,a) \le (2e^t-1)(\delta_x+d_0) + d_0 
 = 2e^t(\delta_x+d_0) - \delta_x = (2e^{t+s}-1)\delta_x.
\]
Hence $D_y(t)\subset D_x(t+s)$, and so $K_y(t)\subset K_x(t+s)$. Using the inequality $h_{K_y(t)} \le h_{K_x(t+s)}$ and omitting the argument $\xi\in B_{X^*}$, we obtain 
\begin{align*}
h_{F(y)}-h_{F(x)}
 &\le\int_0^1[h_{K_x(t+s)}-h_{K_x(t)}]\,dt =\int_0^s [h_{K_x(t+1)}-h_{K_x(t)}]\,dt\\
 &\le 2\delta_x\int_0^s e^{t+1}\,dt=2e\,\delta_x\,(e^s-1)=2e\, d_0
\end{align*}
by \eqref{eq-osc} and the choice of $s$. Interchanging $x,y$ gives $\dH(F(x),F(y))\le 2e\,d(x,y)$. 

If $x\in D$, $y\notin D$, then $\delta_y\le d(x, y)$ and for every $a\in D_y(t)$ we have
\[d(a,x)\le d(a,y)+d(x,y)\le (2e^t-1)\delta_y+d(x,y)\le 2e^t d(x,y).\]
Hence every $f(a)$ in the definition of $K_y(t)$ lies within Hausdorff distance $2e^t d(x,y)$ of $f(x)$. Since $f(x)$ is convex, it follows that $\dH(K_y(t), f(x))\le 2e^t d(x,y)$. Integration over $t\in [0, 1]$ gives $\dH(F(y),f(x))\le 2(e-1)d(x,y)$. 

Thus, $F$ is a $2e$-Lipschitz extension of $f$, which proves the upper bound of Theorem~\ref{thm-banach}. 

\section{A finite-tree criterion for Lipschitz extension}\label{sec-trees}

Let $X$ be a real Banach space with dual $X^*$. 
In this section we reduce the Lipschitz extension problem for $\HH(X)$-valued maps to an inequality for maps from the leaves of a finite tree into $\HH(X)$ and $X^*$. This result will be used to obtain the Hilbert space upper bound in Section~\ref{sec-hilbertupper} and lower bounds in Sections~\ref{sec-sharp} and~\ref{sec-consequences}.

Consider a finite tree $T$ with edge lengths $\ell_a>0$ for its edges $a$, and let $d_T$ be the path metric on the vertex set $V(T)$. Designate a leaf (degree-one vertex) $o$ as the root of $T$, and let $I$ be the set of all other leaves. For an edge $a$ and a leaf $i\in I$ write $a\prec i$, or $i\succ a$, when the path from $o$ to $i$ passes through $a$. Given $\varphi_i\in X^*$ for $i\in I$, put $\Phi_a=\sum_{i\succ a}\varphi_i$.

\begin{proposition}\label{prop-tree}
Let $X$ be reflexive and $L\ge1$. The following are equivalent.
\begin{enumerate}
 \item[(i)] $\HH(X)$ is an absolute $L$-Lipschitz retract.
 \item[(ii)] For every $T$ as above, every $1$-Lipschitz map $f : I\cup\{o\} \to \HH(X)$ extends to an $L$-Lipschitz map $F : V(T) \to \HH(X)$.
 \item[(iii)] For every $T$ as above, every $1$-Lipschitz map $f : I\cup\{o\} \to \HH(X)$, and every $w\in f(o)$, there is a map $g : V(T)\to X$ such that $g(o)=w$, $g(i)\in f(i)$ for $i\in I$, and $\|g(u)-g(v)\|\le L\ell_a$ for each edge $a$ with endpoints $u,v$.
 \item[(iv)] For every $T$, $f$, and $w$ as in \textup{(iii)}, and any map $i\mapsto \varphi_i\in X^*$ of leaves $i\in I$,
\begin{equation}
 \sum_{i\in I}\inf_{z\in f(i)}\varphi_i(z-w)\le L\sum_a\ell_a\|\Phi_a\|.\label{eq-tree}
\end{equation}
\end{enumerate}
\end{proposition}

\begin{proof}
(i)$\Rightarrow$(ii). Apply the extension property in (i) to $f$, regarding $I\cup\{o\}$ as a subset of the metric space $(V(T),d_T)$.

(ii)$\Rightarrow$(iii). Let $F$ be the extension in (ii) and put $g(o)=w$. Moving away from $o$, let $g(v)$ be a point of $F(v)$ nearest to $g(u)$, where $u$ is the neighbor of $v$ closer to $o$. Such points exist because $F(v)$ is weakly compact. Then $\|g(u)-g(v)\|\le\dH(F(u),F(v))\le L\ell_a$ for the edge $a$ joining $u$ and $v$, and $g(i)\in F(i)=f(i)$ for $i\in I$.

(iii)$\Leftrightarrow$(iv). Fix $T$, $f$ and $w$. Choose increments $\Delta_a\in X$ with $\|\Delta_a\|\le L\ell_a$ on the edges, and let $g(v)$ be $w$ plus the sum of the increments along the path from $o$ to $v$. These are exactly the maps $g$ satisfying the conditions of (iii) other than $g(i)\in f(i)$.  For such a map $g$ and $i\in I$ we have $g(i)-w=\sum_{a\prec i}\Delta_a$. Exchanging the order of summation and using $\Phi_a=\sum_{i\succ a}\varphi_i$, we get
\[
 \sum_{i\in I}\varphi_i(g(i)-w)=\sum_{i\in I}\sum_{a\prec i}\varphi_i(\Delta_a)=\sum_a\Phi_a(\Delta_a).
\]
Each term on the right involves only one increment, and the increments can be chosen independently. Since $\sup\{\Phi_a(\Delta):\|\Delta\|\le L\ell_a\}=L\ell_a\|\Phi_a\|$, it follows that
\begin{equation}
 \sup_g\sum_{i\in I}\varphi_i(g(i)-w)=L\sum_a\ell_a\|\Phi_a\|,\label{eq-supW}
\end{equation}
where the supremum is over all maps $g$ built from increments as above. The restrictions of all such $g$ to $I$ form a convex set $W\subset X^I$. It is weakly compact, being the image of the weakly compact set $\prod_a L\ell_a B_X$ of increment choices under the affine map $(\Delta_a)_a\mapsto\bigl(w+\sum_{a\prec i}\Delta_a\bigr)_{i\in I}$, which is weak-to-weak continuous. Property (iii) says that $W$ meets $\prod_{i\in I}f(i)$.

If (iii) holds, take $g$ as in (iii). Since $g(i)\in f(i)$, the left side of \eqref{eq-tree} is at most $\sum_i\varphi_i(g(i)-w)$, which is at most $L\sum_a\ell_a\|\Phi_a\|$ by \eqref{eq-supW}. This proves (iv). Conversely, if (iii) fails, then $W$ and $\prod_{i\in I}f(i)$ are disjoint weakly compact convex subsets of $X^I$. By the separation theorem there are $\varphi_i\in X^*$ such that
\[
 \sup_g\sum_{i\in I}\varphi_i(g(i))<\inf\Bigl\{\sum_{i\in I}\varphi_i(z_i):z_i\in f(i)\Bigr\}=\sum_{i\in I}\inf_{z\in f(i)}\varphi_i(z).
\]
Subtracting $\sum_i\varphi_i(w)$ from both sides and using \eqref{eq-supW} shows that \eqref{eq-tree} fails for these $\varphi_i$.

(iii)$\Rightarrow$(i). Let $D$ be a nonempty subset of a metric space $(M,d_M)$ and let $f\colon D\to\HH(X)$ be $1$-Lipschitz. We construct an $L$-Lipschitz extension $F\colon M\to\HH(X)$, following the rooted-tree construction of Fefferman and Shvartsman~\cite[\S5]{FS}.

For $x\in M$, a \emph{test at $x$} is a finite tree $T$ with positive edge lengths and a distinguished vertex $r$, called its root, together with a $1$-Lipschitz map $\lambda\colon(V(T),d_T)\to(M,d_M)$ such that $\lambda(r)=x$ and $\lambda(v)\in D$ for every leaf $v\ne r$. We also require $T$ to have a leaf other than $r$. Since $d_T$ is a path metric, $\lambda$ is $1$-Lipschitz as soon as $d_M(\lambda(u),\lambda(v))\le\ell_a$ for each edge $a$ with endpoints $u,v$. A map $g\colon V(T)\to X$ is \emph{admissible} if $\|g(u)-g(v)\|\le L\ell_a$ for each edge $a$ with endpoints $u,v$, and $g(v)\in f(\lambda(v))$ for each leaf $v\ne r$. Let $O(T)$ be the set of values $g(r)$ of admissible maps $g$. Since $\lambda$ is $1$-Lipschitz, so is $f\circ\lambda$ on $\lambda^{-1}(D)$. This lets us apply (iii) to trees built from tests, as follows.

(a) If $x\in D$, then $f(x)\subset O(T)$. Given $w\in f(x)$, split $T$ at $r$ into branches. In each branch $r$ is a leaf with $\lambda(r)=x$, so (iii) with this root and root value $w$ gives a map on the branch. Together these maps form an admissible map $g$ with $g(r)=w$.

(b) The set $O(T)$ is nonempty. Pick $q\in D$ and attach to $r$ a new leaf $o$ with $\lambda(o)=q$, by an edge of positive length at least $d_M(x,q)$, so that $\lambda$ remains $1$-Lipschitz. Rooted at $o$, the enlarged tree is a test at $q$, so by (a) it has an admissible map. Its restriction to $V(T)$ is admissible for $T$.

(c) The set $O(T)$ is convex and weakly compact. Indeed, the admissible maps form a closed convex subset of $X^{V(T)}$. It is bounded, since $g(v)\in f(\lambda(v))$ at some leaf $v$ and the edge bounds control $g$ elsewhere. By reflexivity this set is weakly compact, and $O(T)$ is its image under $g\mapsto g(r)$.
 
(d) Gluing tests $T_1,\dots,T_n$ at $x$ along their roots gives a test $T$ at $x$ with $O(T)\subset O(T_1)\cap\dots\cap O(T_n)$, since admissible maps on $T$ restrict to admissible maps on each $T_k$.

Now let $F(x)=f(x)$ for $x\in D$, and let $F(x)$ be the intersection of the sets $O(T)$ over all tests $T$ at $x$ for $x\in M\setminus D$. By (b), (c) and (d), the sets $O(T)$ have the finite intersection property, so weak compactness makes $F(x)$ a nonempty bounded closed convex set. By (a) and the definition of $F$, we have $F(x)\subset O(T)$ for every test $T$ at $x$.

It remains to estimate $\dH(F(x),F(y))$ for distinct $x,y\in M$. Put $\delta=d_M(x,y)$, fix $p\in F(x)$, and let $B$ be the closed ball of radius $L\delta$ about $p$. There are two cases to consider. 

\textsc{Case 1: $y\in D$.} Consider the test at $x$ consisting of a single edge of length $\delta$ from $r$ to a leaf $v$ with $\lambda(v)=y$. An admissible map $g$ with $g(r)=p$ satisfies $g(v)\in f(y)=F(y)$ and $\|g(v)-p\|\le L\delta$. Thus $F(y)\cap B\ne \varnothing$. 

\textsc{Case 2: $y\notin D$.} Let $T$ be a test at $y$ with root $r$, and attach to $r$ a new leaf $o$ with $\lambda(o)=x$ by an edge of length $\delta$. Rooted at $o$, the enlarged tree is a test at $x$, so it has an admissible map $g$ with $g(o)=p$. The restriction of $g$ to $T$ is admissible, and $\|g(r)-p\|\le L\delta$, so $g(r)\in O(T)\cap B$. By (d), applied to tests at $y$, the weakly compact sets $O(T)\cap B$ have the finite intersection property, and therefore $F(y)\cap B\ne \varnothing$. 

Thus every point of $F(x)$ is within $L\delta$ of $F(y)$. Interchanging $x$ and $y$ shows that $F$ is $L$-Lipschitz, so $F$ is an $L$-Lipschitz extension of $f$, which proves (i).
\end{proof}

Reflexivity is used in the implication (iii)$\Rightarrow$(i), where weak compactness gives the sets $O(T)$ a common point. It also gives the exact constant in (ii)$\Rightarrow$(iii) and (iv)$\Rightarrow$(iii). Without it, approximate nearest points, and separation from a neighborhood of $W$, give these two implications with any constant larger than $L$. Hence (i)$\Rightarrow$(iv) holds for every Banach space $X$, and a violation of \eqref{eq-tree} bounds $\Lambda_{\HH}(X)$ from below. Only the converse needs reflexivity, and all our applications of Proposition~\ref{prop-tree} are to Hilbert spaces or finite-dimensional spaces.

\section{The upper bound of Theorem~\ref{thm-hilbert}} \label{sec-hilbertupper}

Let $H$ be a real Hilbert space and identify $H^*$ with $H$. By Proposition~\ref{prop-tree} with $X=H$, the upper bound of Theorem~\ref{thm-hilbert} for $C=H$ amounts to \eqref{eq-tree} with $L=\sqrt{8e}$. Fix $T$, $f$, $w$ and $\varphi_i$ as in Proposition~\ref{prop-tree}(iv). By perturbing each $\varphi_i$, we may assume that the sum $\Phi_a=\sum_{i\succ a}\varphi_i$ is nonzero for every edge $a$.

\subsection{A height function}
For each edge $a$ let $r_a= \ell_a/\|\Phi_a\|$ and define the energy of a 
probability measure $\mu$ on $I$ by 
$\mathcal E(\mu)=\sum_a r_a\mathcal M_a^2$, where $\mathcal M_a=\sum_{i\succ a}\mu_i$ is the total mass of the leaves separated from the root by $a$. 
Let $\mu$ minimize $\mathcal E$.

If an infinitesimal mass is transferred from a leaf $j$ to a leaf $i$, the derivative of $\mathcal E$ is $2(S_i-S_j)$, where $S_i=\sum_{a\prec i} r_a\mathcal M_a$ is a sum over the path from the root to $i$.  
Every leaf must have positive mass at the minimum. Indeed, suppose
$\mu_i=0$. Let $b$ be the first zero-mass edge on the path to $i$, and
let $v$ be the endpoint of $b$ closer to the root. Some descendant leaf $j$ of $v$ has $\mu_j>0$. Moving a small
amount of mass from $j$ to $i$ changes only the terms below $v$. Because
the path to $i$ contains the zero-mass edge $b$ while the path to $j$
does not, we have $S_i<S_j$. Hence the directional derivative
$2(S_i-S_j)$ is negative, contradicting the minimality of $\mu$.

Since every leaf has positive mass, transfers are feasible in both
directions between any pair of leaves. Therefore, $\mu$ satisfies $S_i=S_j$ for all $i,j\in I$. Denote the common value by $R$. 
Define the height of each vertex of $T$ so that the root has height $R$ and moving away from the root decreases the height by $r_a\mathcal M_a$ across each edge $a$. Along every root-to-leaf path the total drop is $R$, so every non-root leaf lies at height $0$. Let $\eta$ denote this height function.

\begin{figure}[htbp]
\centering
\begin{tikzpicture}[x=0.88cm,y=0.67cm, every node/.style={font=\small}]
 \coordinate (o) at (0,3.28);
 \coordinate (v) at (0,2.62);
 \coordinate (a) at (-1.20,1.42);
 \coordinate (b) at (1.20,.62);
 \coordinate (l1) at (-2.0,0);
 \coordinate (l2) at (-.53,0);
 \coordinate (l3) at (.55,0);
 \coordinate (l4) at (2.0,0);
 \draw[densely dashed,thin,gray] (-2.2,1.92)--(2.18,1.92) node[right,black]{$s$};
 \draw[densely dashed,thin,gray] (-2.2,.95)--(2.18,.95) node[right,black]{$\theta s$};
 \draw[semithick] (o)--(v)--(a)--(l1) (a)--(l2) (v)--(b)--(l3) (b)--(l4);
 \foreach \pt in {o,v,a,b,l1,l2,l3,l4}{\fill (\pt) circle (1.25pt);}
 \node[right] at (o){$o$};
 \node[below] at (l1){$1$}; \node[below] at (l2){$2$};
 \node[below] at (l3){$3$}; \node[below] at (l4){$4$};
\end{tikzpicture}
\caption{Vertical position is the height $\eta$. At height $s$ the partition is $\mathcal P_s=\{\{1,2\},\{3,4\}\}$. At the lower height $\theta s$ the part $\{1,2\}$ has split, while $\{3,4\}$ stays together.}
\label{fig-height}
\end{figure}
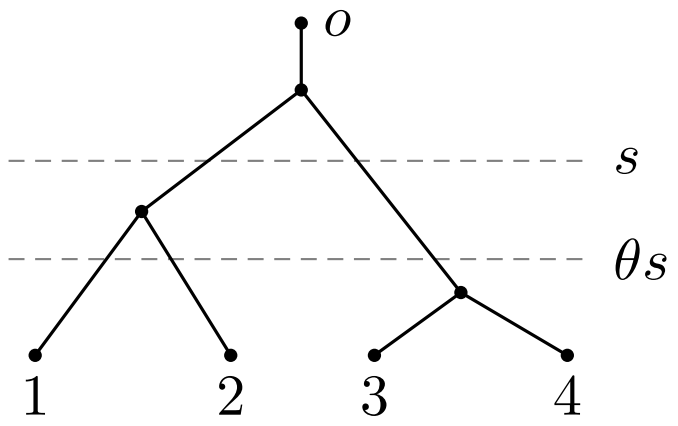

\subsection{Integral identities for a martingale.}\label{sec-martingale}
Let $0<t<R$. An edge $a$ with endpoints $u$ and $v$, where $v$ is farther from the root, is \emph{cut at height $t$} if $\eta(v)<t\le\eta(u)$. The height strictly increases along the path from a non-root leaf to the root, so each such path contains exactly one edge cut at height $t$. Hence the descendant sets $\{i:i\succ a\}$ of the edges cut at height $t$ partition $I$. Denote this partition by $\mathcal P_t$. As $t$ decreases, the partitions $\mathcal P_t$ refine one another, forming a filtration on $I$ (Figure~\ref{fig-height}).

Let $(Y_t)_{0<t<R}$ be the Doob martingale associated with the random variable $Y_0(i) = \varphi_i/\mu_i$ on the probability space $(I, \mu)$ with the filtration $(\mathcal P_t)_{0<t<R}$. That is, 
$Y_t=\EE_\mu[Y_0\mid\mathcal P_t]$. 
If $a$ is a cut edge at height $t$, then
$Y_t(i)=\Phi_a/\mathcal M_a$ for every descendant $i$ of $a$, which is immediate from the definitions of $\Phi_a$ and $\mathcal M_a$. 
 
Set $Y_t=0$ for $t>R$ and consider the function $d_s(i)=\int_0^s \|Y_t(i)\|\,dt$. We claim that $d_s(i)$ is the distance in $T$ from the leaf $i$ to the
point on the geodesic $[i,o]$ having height $s$ (or to the root $o$ if
$s\ge R$.) Indeed, for each edge $a$ on this geodesic we have $\|Y_t(i)\|=\|\Phi_a\|/\mathcal M_a$ when $t$ lies between the heights of the endpoints of $a$. The difference of these heights being $r_a\mathcal M_a$, the contribution of edge $a$ amounts to $ 
\|\Phi_a\| r_a = \ell_a$. Thus, integrating $\|Y_t\|$ reproduces the tree metric on $T$. In particular, if two leaves $i$ and $j$ belong to the same part of
$\mathcal P_s$, then the points at height $s$ on the paths $[i,o]$ and $[j,o]$ coincide and we obtain
\begin{equation}\label{eq-triangle}
 d_T(i,j)\le d_s(i)+d_s(j)\qquad\text{if $i$ and $j$ lie in the same part of $\mathcal P_s$.}
\end{equation}

The second integral identity with $Y_t$ that we need is 
\begin{equation} \label{eq-energy}
\int_0^\infty\|Y_t\|_2^2\,dt
= \sum_a\ell_a\|\Phi_a\|
\end{equation}
where $\|\cdot\|_2$ is the $L^2(I,\mu)$ norm. Indeed, $\|Y_t\|_2^2$ is the sum of $\mathcal M_a (\|\Phi_a\|/\mathcal M_a)^2$ over the edges $a$ cut at height $t$. Therefore, the
contribution of each edge $a$ to the integral in~\eqref{eq-energy} is 
\[
\mathcal M_a\left(\frac{\|\Phi_a\|}{\mathcal M_a}\right)^2
(r_a\mathcal M_a) = \ell_a  \|\Phi_a\| 
\]
using $r_a = \ell_a/\|\Phi_a\|$.

\subsection{Comparison between heights}
We now prove \eqref{eq-tree} with $L=\sqrt{8e}$. The idea is to replace each functional $\varphi_i$ by its conditional averages $Y_s(i)$ over coarser and coarser parts of $I$, and to follow the left side of \eqref{eq-tree} as the height $s$ increases from $0$ to $R$. For small $s$ nothing has been averaged yet. Above $R$ we have set $Y_s=0$. So the left side of \eqref{eq-tree} is the total change of the quantity we follow (denoted $\Psi$ below), from $s=0$ to $s>R$. We control the change by comparing each height $s$ with the finer heights below it. 

For $s>0$ let
\[
 \Psi(s)=\sum_{i\in I}\mu_i\min_{x\in f(i)}\inner{Y_s(i)}{x-w}.
\]
The minima exist because each $f(i)$ is weakly compact. If $s$ is smaller than the height of every non-leaf vertex, then every cut edge at height $s$ ends at a leaf, so $Y_s(i)=\varphi_i/\mu_i$ and $\Psi(s)$ equals the left side of \eqref{eq-tree}. We denote this value by $\Psi(0+)$. For $s>R$ we have $Y_s=0$ by our convention, hence $\Psi(s)=0$. Between consecutive vertex heights $Y_s$ does not change, so $\Psi$ is a step function. Our goal is the bound $\Psi(0+)\le\sqrt{8e}\sum_a\ell_a\|\Phi_a\|$.

Fix $0<\theta\le1$; it will be chosen at the end. For a function $\psi$ on $(0,\infty)$ let
\[
 \psi^*(s)=\frac1{\theta s}\int_0^{\theta s}\psi(t)\,dt
\]
be its average over the interval $(0,\theta s)$. Applied to the martingale, this gives $Y^*_s=\frac1{\theta s}\int_0^{\theta s}Y_t\,dt$. When $s<R$, all the partitions $\mathcal P_t$ with $t<\theta s$ refine $\mathcal P_s$, as in Figure~\ref{fig-height}.

The key estimate bounds how much $\Psi$ can increase when the height $s$ is replaced by the finer heights below $\theta s$: for almost every $s>0$,
\begin{equation} \label{eq-step}
 \Psi^*(s)-\Psi(s)\le 2\|d_s\|_2\|Y^*_s\|_2.
\end{equation}
Recall that $\|Y^*_s\|_2^2=\sum_i\mu_i\|Y^*_s(i)\|^2$ and $\|d_s\|_2^2=\sum_i\mu_i d_s(i)^2$.

To prove \eqref{eq-step}, first let $s<R$ be different from all vertex heights. Since $\Psi(t)$ is a minimum, any choice of points in the sets $f(j)$ bounds $\Psi(t)$ from above. We choose these points at random, using a second leaf from the same part of $\mathcal P_s$. Choose a part of $\mathcal P_s$ with probability equal to its $\mu$-mass, and then choose leaves $i$ and $j$ in this part independently, each according to $\mu$ restricted to the part and normalized. Write $\EE$ for the expectation over this random choice. Each of $i$ and $j$ has distribution $\mu$. Moreover, given $i$, the leaf $j$ is distributed according to $\mu$ conditioned on the part of $\mathcal P_s$ containing $i$. Since $\mathcal P_t$ refines $\mathcal P_s$ for $t<s$, the martingale property gives $\EE[Y_t(j)\mid i]=Y_s(i)$ for $0<t<s$, and hence
\begin{equation}
 \EE[Y^*_s(j)\mid i]=Y_s(i).\label{eq-cond}
\end{equation}

For each $i$ choose $p_i\in f(i)$ attaining the minimum in $\Psi(s)$, and let $q_{ij}\in f(j)$ be a point nearest to $p_i$. Using $q_{ij}$ as the test point for $j$ at every height $t<\theta s$ gives $\Psi(t)\le\EE\inner{Y_t(j)}{q_{ij}-w}$, and averaging gives $\Psi^*(s)\le\EE\inner{Y^*_s(j)}{q_{ij}-w}$. On the other hand, \eqref{eq-cond} gives $\Psi(s)=\EE\inner{Y_s(i)}{p_i-w}=\EE\inner{Y^*_s(j)}{p_i-w}$. Subtracting, we obtain
\[
 \Psi^*(s)-\Psi(s)\le\EE\inner{Y^*_s(j)}{q_{ij}-p_i}\le\EE\bigl[\|Y^*_s(j)\|\,\|q_{ij}-p_i\|\bigr].
\]
Since $f$ is $1$-Lipschitz and $i,j$ lie in the same part of $\mathcal P_s$, \eqref{eq-triangle} gives
\[
 \|q_{ij}-p_i\|\le\dH(f(i),f(j))\le d_T(i,j)\le d_s(i)+d_s(j).
\]
Because $i$ and $j$ both have distribution $\mu$, the Cauchy--Schwarz inequality bounds each of $\EE[\|Y^*_s(j)\|d_s(i)]$ and $\EE[\|Y^*_s(j)\|d_s(j)]$ by $\|Y^*_s\|_2\|d_s\|_2$. This proves \eqref{eq-step} for $s<R$.

For $s>R$ we have $\Psi(s)=0$, and the martingale property is no longer available. Instead we compare with the root, where $w\in f(o)$. Let $z_i$ be the point of $f(i)$ nearest to $w$, and use it as the test point for $i$ at every height. Since $w\in f(o)$ and $s\ge R$, we have $\|z_i-w\|\le\dH(f(o),f(i))\le d_T(o,i)=d_s(i)$. Therefore $\Psi^*(s)\le\sum_i\mu_i\inner{Y^*_s(i)}{z_i-w}\le\|Y^*_s\|_2\|d_s\|_2$, which is even better than \eqref{eq-step}.

\subsection{Integration over heights}
To turn \eqref{eq-step} into a bound for $\Psi(0+)$, we integrate it against $ds/s$. Writing $\Psi^*(s)=\theta^{-1}\int_0^\theta \Psi(ts)\,dt$, we apply Frullani's formula~\cite{Ostrowski} to the inner integral below:
\begin{equation}\label{eq-logbalance}
\begin{aligned}
 \int_0^\infty [\Psi^*(s)-\Psi(s)]\,\frac{ds}{s}
 &= \frac{1}{\theta}\int_0^\theta
    \left(\int_0^\infty [\Psi(ts)-\Psi(s)]\,\frac{ds}{s}\right)dt \\
 &= \frac{\Psi(0+)}{\theta}\int_0^\theta \log(1/t)\,dt
  = (1-\log\theta)\Psi(0+).
\end{aligned}
\end{equation}
On the right in~\eqref{eq-step} we apply the Cauchy-Schwarz inequality
\begin{equation}\label{eq-apply-c-s}
 \int_0^\infty 2\|d_s\|_2\|Y^*_s\|_2 \,\frac{ds}{s} 
 \le 2\Bigl(\int_0^\infty\Bigl\|\frac{d_s}{s}\Bigr\|_2^2\,ds\Bigr)^{1/2}\Bigl(\int_0^\infty\|Y^*_s\|_2^2\,ds\Bigr)^{1/2}
\end{equation}
and proceed to estimate the factors in~\eqref{eq-apply-c-s}. 

For $0<t<u<R$ the martingale property gives $Y_u=\EE_\mu[Y_t\mid\mathcal P_u]$, hence $\inner{Y_t}{Y_u}_{L^2}=\|Y_u\|_2^2$. If $u>R$, then $Y_u=0$ by our convention and both sides vanish. Thus $\inner{Y_t}{Y_u}_{L^2}=\|Y_{\max\{t,u\}}\|_2^2$ holds in either case. 
Since $Y^*_s$ is the average of $Y_t$ over $0<t<\theta s$, the inner product $\|Y^*_s\|_2^2=\inner{Y^*_s}{Y^*_s}_{L^2}$ is the average of $\inner{Y_t}{Y_u}_{L^2}$ over $(t,u)\in(0,\theta s)^2$. Grouping the pairs $(t,u)$ according to the value $v=\max\{t,u\}$, we get
\begin{equation}\label{eq-average-pre}
\begin{aligned}
 \|Y^*_s\|_2^2
 &=\frac{1}{(\theta s)^2}\int_0^{\theta s}\!\!\int_0^{\theta s}\inner{Y_t}{Y_u}_{L^2}\,dt\,du
 =\frac{1}{(\theta s)^2}\int_0^{\theta s}\!\!\int_0^{\theta s}\|Y_{\max\{t,u\}}\|_2^2\,dt\,du\\
 &=\frac{2}{(\theta s)^2}\int_0^{\theta s}v\|Y_v\|_2^2\,dv.
\end{aligned}
\end{equation}
In the last step we used that the pairs with $\max\{t,u\}\le v$ form a square of area $v^2$, so the pairs with $\max\{t,u\}$ near $v$ have measure $2v\,dv$. 
Integrating~\eqref{eq-average-pre} in $s$, exchanging the order of integration and using~\eqref{eq-energy} we obtain
\begin{equation}\label{eq-average}
\int_0^\infty\|Y^*_s\|_2^2\,ds=\frac{2}{\theta}\int_0^\infty\|Y_v\|_2^2\,dv=\frac{2}{\theta}\sum_a\ell_a\|\Phi_a\|.
\end{equation}

To estimate the integral with $d_s$, recall that $d_s(i)=\int_0^s\|Y_t(i)\|\,dt$ and apply Hardy's inequality~\cite[\S9.8]{HLP}:
\begin{equation}\label{eq-apply-hardy}
 \int_0^\infty\Bigl(\frac{1}{s}\int_0^s \|Y_t(i)\| \,dt\Bigr)^2ds \le 4\int_0^\infty \|Y_t(i)\|^2\,dt.
\end{equation}
Integrating~\eqref{eq-apply-hardy} with respect to $\mu$ (that is, multiplying by $\mu_i$ and summing over $i$) we obtain
\begin{equation}\label{eq-hardy}
 \int_0^\infty\Bigl\|\frac{d_s}{s}\Bigr\|_2^2\,ds\le4\int_0^\infty\|Y_t\|_2^2\,dt=4\sum_a\ell_a\|\Phi_a\|,
\end{equation}
where the last step is again~\eqref{eq-energy}. Returning to the inequality~\eqref{eq-apply-c-s}, we note that it yields 
\begin{equation}\label{eq-note-yields}
 \int_0^\infty 2\|d_s\|_2\|Y^*_s\|_2 \,\frac{ds}{s} 
 \le 2\sqrt{\frac{8}{\theta}}  \sum_a\ell_a\|\Phi_a\|
\end{equation}

\subsection{Conclusion: the upper bound for Hilbert spaces} Integrating~\eqref{eq-step} with respect to $ds/s$ and using~\eqref{eq-logbalance} and \eqref{eq-note-yields} we obtain
\[
 (1-\log\theta)\Psi(0+)
 \le 2\Bigl(\int_0^\infty\Bigl\|\frac{d_s}{s}\Bigr\|_2^2ds\Bigr)^{1/2}\Bigl(\int_0^\infty\|Y^*_s\|_2^2\,ds\Bigr)^{1/2}
 \le 2\sqrt{\frac{8}{\theta}}\,\sum_a\ell_a\|\Phi_a\|.
\]
With $\theta=1/e$ this becomes $\Psi(0+) \le \sqrt{8e}\sum_a\ell_a\|\Phi_a\|$. 
Since $\Psi(0+)$ is the left side of \eqref{eq-tree}, this proves~\eqref{eq-tree} with $L=\sqrt{8e}$. By Proposition~\ref{prop-tree}, $\HH(H)$ is an absolute $\sqrt{8e}$-Lipschitz retract for any Hilbert space $H$. 

\section{Sharpness on a common family of trees}\label{sec-sharp}

The lower bounds come from data on a single family of trees that violate \eqref{eq-tree} when $L$ is below $2e$ or $\sqrt{8e}$, respectively.

Fix an integer $m\ge 2$ and let $b=m^2$. Take the full $b$-ary tree of height $m$ with unit length edges, and attach a new root leaf $o$ to its top vertex by an additional edge of length $m$. The set of non-root leaves is identified with $I=\{1,\ldots,b\}^m$ by encoding each leaf $i$ as a word $(i_m,\ldots,i_1)$ read from the top. An edge at level $r$, $1\le r\le m$, joins heights $r$ and $r-1$ above the leaves. The words below it share the digits $i_m,\ldots,i_r$, while the digits $i_{r-1},\ldots,i_1$ are free. Words that first differ at digit $s$ have distance $2s$, and $d_T(o,i)=2m$.

\subsection{The Banach space example}\label{sec-banachexample}
Let $V_m$ consist of real functions $u(z)=\sum_{r=1}^m u_r(z_r)$ on $I$ with each $u_r$ of mean zero on $\{1,\ldots,b\}$. Equip $V_m$ with the norm $\Lip(u)$ on $I$ and put $E_m=V_m^*$. Let $f(i)=\{x_i\}$, where $x_i\in E_m$ is evaluation at $i$, and $f(o)=\{0\}$. The map $f$ is $1$-Lipschitz because $\|x_i-x_j\|\le d_T(i,j)$ by definition, and $\|x_i\|\le 2m$ since every $u\in V_m$ has mean zero. 
Using Iverson bracket notation ($[P]=1$ if $P$ is true, $0$ if false) we define $\varphi_i \in E_m^*=V_m$ by 
\begin{equation}\label{eq-define-phi-i}
 \varphi_i(z)= 
 \sum_{r=1}^m \frac{[z_r=i_r]-1/b}{r}\qquad (i\in I). 
\end{equation}
Each term in the sum has mean zero, and the sum of all $\varphi_i$ is identically zero. Moreover, $\varphi_i (i)=(1-1/b)H_m$ where 
$H_m=\sum_{r=1}^m 1/r$ is the $m$th harmonic number. 
With the above choices of $T$, $f$, $\varphi_i$, the left side of~\eqref{eq-tree} evaluates to 
\begin{equation}\label{eq-evaluated-lhs}
\sum_i\varphi_i(x_i)=\sum_i\varphi_i(i)=b^m (1-1/b)H_m
\end{equation}
since $w=0$ is forced by $f(o)=\{0\}$. We turn to estimating the other side of~\eqref{eq-tree}.  

On the long added edge $\Phi_a=\sum_i\varphi_i=0$. 
Let $a$ be an edge at level $r\in \{1,\dots, m\}$. Summing~\eqref{eq-define-phi-i} over the leaves $i$ descendant from $a$ yields 
\begin{equation}\label{eq-sum-Phi}
\Phi_a(z) = \sum_{j=r}^m \sum_{i\succ a} \frac{[z_j=i_j]-1/b}{j},
\end{equation}
where the terms with $j<r$ cancel out, because the condition $i\succ a$ does not restrict the $j$th digit of $i$. For $j\ge r$ all leaves $i\succ a$ share the digit $i_j$, so each inner sum in~\eqref{eq-sum-Phi} equals $b^{r-1}([z_j=i_j]-1/b)/j$ for any such $i$. To estimate $\|\Phi_a\|$, which is the Lipschitz constant of $\Phi_a$, consider two words $z$ and $\hat z$ with $d_T(z, \hat z)=2s$. The terms with $j>s$ in the sum~\eqref{eq-sum-Phi} contribute equally to $\Phi_a(z)$ and $\Phi_a(\hat z)$. In particular, $\Phi_a(z)=\Phi_a(\hat z)$ if $s<r$. For $s\ge r$ we have 
\[
\frac{|\Phi_a(z)-\Phi_a(\hat z)|}{b^{r-1}} \le \sum_{j=r}^s \frac{1}{j} \le \frac{1}{r} + \int_r^s \frac{dt}{t} = \frac{1}{r} + \log \frac{s}{r} \le \frac{1}{r} +  \frac{s}{er},\] 
where the last step uses $\log (ex) \le x$. Dividing by $d_T(z, \hat z)=2s$ we obtain 
\[
\frac{|\Phi_a(z)-\Phi_a(\hat z)|}{d_T(z, \hat z)} \le b^{r-1} \Bigl(\frac{1}{2rs} +  \frac{1}{2er}\Bigr)
\le b^{r-1} \Bigl(\frac{1}{2r^2} +  \frac{1}{2er}\Bigr),
\]
where the right hand side provides an upper bound for $\|\Phi_a\|$. As there are $b^{m+1-r}$ edges at level $r$ and each has length $\ell_a=1$, it follows that 
\begin{equation}\label{eq-bounded-rhs}
\sum_a\ell_a\|\Phi_a\|\le b^m\sum_{r=1}^m\Bigl(\frac1{2r^2} + \frac1{2er} \Bigr)\le b^m \Bigl(1 + \frac{H_m}{2e}\Bigr).
\end{equation}
Combining \eqref{eq-tree}, \eqref{eq-evaluated-lhs} and \eqref{eq-bounded-rhs} we obtain 
\begin{equation} \label{eq-banach-lower}
 \Lambda_{\HH}(E_m)\ge\frac{(1-1/b)H_m}{1 + H_m/(2e)}\to 2e \qquad \text{as } m\to\infty.
\end{equation}
The relation $b=m^2$ was not used in the derivation of~\eqref{eq-banach-lower}; we only needed $b\to\infty$ as $m\to\infty$. It will be used in the Hilbert space case, which is more complex. 

\subsection{The Hilbert space example}\label{sec-hilbertexample}
Let $n=(m-1)b$, let $e_{r,k}$, $2\le r\le m$, $1\le k\le b$, be an orthonormal basis of $\ell_2^n$, and write $x_{r,k}=\inner{x}{e_{r,k}}$. Put $t_r=(r-1)^{-2}$ for $2\le r\le m$ and $t_{m+1}=0$, and let $w_r=\sqrt{t_r-t_{r+1}}$. Since $w_j^2=t_j-t_{j+1}$, the sum $\sum_{j=r}^m w_j^2$ telescopes to $t_r$ for $2\le r\le m$; in particular, $\sum_{j=2}^m w_j^2=1$.

Put $\kappa=\sqrt{8e}$. Let $f(o)$ be the box $Q=\prod_{r,k}[0, w_r^{-1} \kappa \log m]$. For $i\in I$ let $f(i)$ be the polytope that consists of all $x\in Q$ that satisfy the linear inequalities
\begin{equation} \label{eq-faces}
 \sum_{r=k}^m w_r x_{r,i_r}\ge\kappa\log \frac{m}{k-1},\qquad 2\le k\le m.
\end{equation}
The upper corner of $Q$, where $w_r x_{r,k} = \kappa \log m$ for all $r,k$, is contained in every $f(i)$, so these polytopes  are  nonempty. 

\begin{lemma}\label{lem-dist}
The map $f$ is $1$-Lipschitz.
\end{lemma}

\begin{proof}
Let $i\ne j$ be leaves that first differ at digit $s$, so that $d_T(i,j)=2s$. By symmetry it suffices to show that every point $x\in f(i)$ lies within distance $2s$ of $f(j)$. The constraints~\eqref{eq-faces} for $i$ and for $j$ involve only the coordinates $x_{r,i_r}$ and $x_{r,j_r}$, respectively, and these coincide for $r>s$. We move from $x$ to $f(j)$ by increasing the coordinates $x_{r,j_r}$, and then cut back the coordinates that leave the box $Q$.

\textsc{The shortfall.} Write $S_{j,k}(x)=\sum_{r=k}^m w_rx_{r,j_r}$ for the left side of the $k$th constraint for $j$, and define $S_{i,k}$ similarly. For $k>s$ only the digits $r\ge k>s$ enter, and $j_r=i_r$ for these, so $S_{j,k}=S_{i,k}$ and $x$ satisfies the constraint. In particular, $f(i)=f(j)$ when $s=1$. Let $2\le k\le s$. Since $j_r=i_r$ for $r>s$,
\begin{equation}\label{eq-split-constraints}
S_{j, k}(x) = \sum_{r=k}^{s} w_r x_{r,j_r} + \sum_{r=s+1}^m w_r x_{r,i_r}.
\end{equation}
The first sum on the right in~\eqref{eq-split-constraints} is nonnegative because $x\in Q$. The second sum is at least $\kappa\log(m/s)$ by the constraint for $i$ with $k=s+1$ (for $s=m$ both are zero). Comparing with the target $\kappa\log(m/(k-1))$ in~\eqref{eq-faces} we see that to meet the constraints for $j$ it suffices to increase $S_{j, k}(x)$ by
\begin{equation}\label{eq-shortfall}
 \kappa\log\frac{m}{k-1}-\kappa\log\frac ms=\kappa\log\frac{s}{k-1}=\frac{\kappa}{2}\log\bigl(s^2t_k\bigr),\qquad 2\le k\le s.
\end{equation}

\textsc{Increments from a function.} Let $P\colon[0,1]\to\mathbb R$ be a nondecreasing Lipschitz function with $P(0)=0$. Define a vector $v$ by
\begin{equation}\label{eq-increment}
 v_{r,j_r}=\frac{P(t_r)-P(t_{r+1})}{w_r},\qquad 2\le r\le m,
\end{equation}
with all other coordinates zero. The coordinates of $v$ are nonnegative. Since $t_{m+1}=0$, adding $v$ increases $S_{j, k}(x)$ by the telescoping sum
\[
 \sum_{r=k}^m w_rv_{r,j_r}=\sum_{r=k}^m\bigl(P(t_r)-P(t_{r+1})\bigr)=P(t_k).
\]
The intervals $[t_{r+1},t_r]$, $2\le r\le m$, partition $[0,1]$ and have lengths $w_r^2$. By the Cauchy--Schwarz inequality, $(P(t_r)-P(t_{r+1}))^2\le w_r^2\int_{t_{r+1}}^{t_r}|P'|^2$. From this and~\eqref{eq-increment} we get
\begin{equation}\label{eq-increment-norm}
 \|v\|^2\le\int_0^1|P'(u)|^2\,du.
\end{equation}
This is the role of the weights $w_r=\sqrt{t_r-t_{r+1}}$ in~\eqref{eq-faces}: they make the norm of $v$ controlled by an integral that does not depend on the points $t_r$. By~\eqref{eq-shortfall}, it remains to find $P$ with $P(0)=0$, $P(u)\ge (\kappa/2)\log(s^2u)$ for $0<u\le1$ and $\int_0^1|P'|^2\le4s^2$.

\textsc{The choice of $P$.} Let $P$ be the restriction to $[0,1]$ of the least concave majorant of $(\kappa/2)\log^+(s^2u)$ on $[0,\infty)$, namely: 
\[
P(u)=\begin{cases} \kappa s^2 u / (2e), & 0\le u\le e/s^2,\\ (\kappa/2)\log(s^2u), &  e/s^2 \le u\le 1.\end{cases}
\]
The transition point $e/s^2$ is where the tangent to $\log(s^2u)$ passes through $(0,0)$. 
Since $P'(u)=(\kappa/2)\min(s^2/e, 1/u)$, we have 
\[
 \int_0^1 |P'(u)|^2\,du \le \int_0^{e/s^2} \frac{\kappa^2 s^4}{4e^2}\,du + \int_{e/s^2}^\infty \frac{\kappa^2}{4u^2}\,du=\frac{\kappa^2s^2}{2e}=4s^2,
\]
using the value $\kappa=\sqrt{8e}$ at the end. 

By virtue of~\eqref{eq-increment-norm}, the vector $v$ given by~\eqref{eq-increment} satisfies $\|v\| \le 2s$. For $2\le k\le s$ we have $S_{j, k}(v)= P(t_k) \ge (\kappa/2)\log(s^2t_k)$, which covers the shortfall~\eqref{eq-shortfall}. Hence $x+v$ satisfies all constraints~\eqref{eq-faces} for $j$.

\textsc{Capping.} The point $x+v$ has nonnegative coordinates but may lie outside the box $Q$. Let $y$ be obtained from $x+v$ by replacing each coordinate that exceeds its upper bound in $Q$ with that bound. Then $y\in Q$ and $\|y-x\|\le\|v\|\le2s$. The linear constraints survive capping, because if $S_{j, k}(y)$ involves a capped coordinate $y_{r,j_r}$, then the single term $w_r y_{r,j_r}=\kappa \log m$ is enough to satisfy the lower bound in~\eqref{eq-faces}. Hence $y\in f(j)$, and therefore $x$ is within $2s$ of $f(j)$.

\textsc{The root.} It remains to compare $f(o)=Q$ with $f(j)$, where $d_T(o,j)=2m$. Since $f(j)\subset Q$, it suffices to show that every $x\in Q$ lies within $2m$ of $f(j)$. To do this, we build $x+v$ as above, using $s=m$. Then 
\[
S_{j,k}(x+v)\ge S_{j,k}(v) \ge \kappa \log \frac{m}{k-1},\qquad 2\le k\le m,
\]
so capping $x+v$ produces a point $y\in f(j)$ with $\|x-y\|\le 2m$.
\end{proof}

Identifying $\ell_2^n$ with its dual, we define
\begin{equation}\label{eq-define-phi-hilbert}
 \varphi_i=\sum_{r=2}^m w_r e_{r,i_r}\qquad(i\in I),
\end{equation}
so that $\inner{\varphi_i}{x}=\sum_{r=2}^m w_rx_{r,i_r}$ is the left side of the constraint~\eqref{eq-faces} with $k=2$. Taking $w=0$ in~\eqref{eq-tree}, we find that the left side of~\eqref{eq-tree} satisfies
\begin{equation}\label{eq-evaluated-lhs-hilbert}
 \sum_{i\in I}\min_{x\in f(i)}\inner{\varphi_i}{x}\ge b^m\kappa\log m.
\end{equation}
We turn to estimating the other side of~\eqref{eq-tree}.

Let $a$ be an edge at level $r$. 
If $r=1$, then $a$ ends in a leaf $i$ and $\|\Phi_a\|^2=\|\varphi_i\|^2=
\sum_{j=2}^m w_j^2 = 1$ using the orthonormality of vectors $e_{j,k}$. Suppose $r\ge 2$. All leaves $i\succ a$ share the same digits in positions $r,\dots,m$. The digits in positions $1,\dots,r-1$ are free, so that each of the $b$ values of such a digit occurs for $b^{r-2}$ of the $b^{r-1}$ leaves $i\succ a$. Summing~\eqref{eq-define-phi-hilbert} over $i\succ a$ therefore gives
\[
 \Phi_a=b^{r-1}\sum_{j=r}^m w_je_{j,i_j}+b^{r-2}\sum_{j=2}^{r-1}w_j\sum_{k=1}^be_{j,k},
\]
where $i$ is any leaf with $i\succ a$. Using orthonormality, we obtain
\[
 \|\Phi_a\|^2=b^{2(r-1)}\Bigl(t_r+\frac1b\sum_{j=2}^{r-1} w_j^2\Bigr)\le b^{2(r-1)}\Bigl(t_r+\frac1b\Bigr).
\]
Since $b=m^2$ and $t_r=(r-1)^{-2}$, this gives $\|\Phi_a\|\le b^{r-1}\bigl(\frac1{r-1}+\frac1m\bigr)$.  

For the edge $a$ incident to $o$ the summation over $i\succ a$ includes all $i$, and the same computation gives $\Phi_a=b^{m-1}\sum_{j=2}^mw_j\sum_ke_{j,k}$, so $\|\Phi_a\|=b^{m-1/2}=b^m/m$. As there are $b^{m+1-r}$ edges at level $r$, each of length $1$, while the edge incident to $o$ has length $m$, it follows that
\begin{equation}\label{eq-bounded-rhs-hilbert}
 \sum_a\ell_a\|\Phi_a\|\le b^m+b^m\sum_{r=2}^m\Bigl(\frac1{r-1}+\frac1m\Bigr)+b^m\le b^m\bigl(H_{m-1}+3\bigr),
\end{equation}
where $H_{m-1}$ is a harmonic number. 
Combining \eqref{eq-tree}, \eqref{eq-evaluated-lhs-hilbert} and \eqref{eq-bounded-rhs-hilbert} we obtain
\begin{equation}
 \Lambda_{\HH}(\ell_2^n)\ge\frac{\kappa\log m}{H_{m-1}+3}\to\kappa\qquad\text{as }m\to\infty.\label{eq-hilbert-lower}
\end{equation}

\section{Completing the proofs of Theorems~\ref{thm-banach} and~\ref{thm-hilbert}}
\label{sec-consequences}

We now pass from the finite-dimensional spaces of Section~\ref{sec-sharp} to closed convex sets in infinite-dimensional spaces and complete the proofs of Theorems~\ref{thm-banach} and~\ref{thm-hilbert}. 

\begin{lemma}\label{lem-transfer}
Let $C$ be a nonempty closed convex subset of a Banach space $X$. Suppose $W$ is a finite-dimensional affine subspace of $X$ admitting a nonexpansive affine projection. If $W\cap C$ has nonempty interior in $W$, then $\Lambda_{\HH}(C)\ge\Lambda_{\HH}(W)$.
\end{lemma}

\begin{proof}
Suppose $\HH(C)$ is an absolute $L$-Lipschitz retract. Take $T$ as in Section~\ref{sec-trees} and a $1$-Lipschitz map $f\colon I\cup\{o\}\to\HH(W)$. There is a homothety $S$ of $X$ with center in $W$ such that $S(W\cap C)$ contains all the values of $f$. Since $\HH(S(C))$ is also an absolute $L$-Lipschitz retract, we can 
extend $f$ to an $L$-Lipschitz map $F$ from the vertex set $V(T)$ into $\HH(S(C))$. Apply a nonexpansive affine projection to the values of $F$ and take closures (since the images under projection need not be closed). The result is an $L$-Lipschitz extension of $f$ to a map from $V(T)$ to $\HH(W)$. Thus condition~(ii) of Proposition~\ref{prop-tree} holds for $W$, which implies $\Lambda_{\HH}(W)\le L$.
\end{proof}

\begin{proof}[Proof of Theorem~\ref{thm-banach}]
The upper bound was proved in Section~\ref{sec-banachupper}. For the second part, take the spaces $E_m$ from \eqref{eq-banach-lower} and put
\[
 X=\Big(\bigoplus_{m\ge2}E_m\Big)_2,\qquad
 C=\cconv\bigcup_{m\ge2}2^{-m}B_{E_m}.
\]
The space $X$ is separable and reflexive. The union is totally bounded, and its closed convex hull is compact by approximation by convex hulls of finite nets. For each $m$ the coordinate projection of $X$ onto $E_m$ has norm one, and $C\cap E_m$ contains the ball $2^{-m}B_{E_m}$. Lemma~\ref{lem-transfer} gives $\Lambda_{\HH}(C)\ge\Lambda_{\HH}(E_m)$ and $\Lambda_{\HH}(X)\ge\Lambda_{\HH}(E_m)$. Letting $m\to\infty$ in \eqref{eq-banach-lower}, we obtain $\Lambda_{\HH}(C)\ge2e$ and $\Lambda_{\HH}(X)\ge2e$, completing the proof.
\end{proof}

\begin{proof}[Proof of Theorem~\ref{thm-hilbert}]
Let $C$ be a nonempty closed convex subset of a Hilbert space $H$. By Section~\ref{sec-hilbertupper}, $\HH(H)$ is an absolute $\sqrt{8e}$-Lipschitz retract. The metric projection $P_C$ onto $C$ induces a nonexpansive retraction $K\mapsto\cconv P_C(K)$ of $\HH(H)$ onto $\HH(C)$. Hence $\HH(C)$ is an absolute $\sqrt{8e}$-Lipschitz retract as well.

Suppose the affine span of $C$ is infinite-dimensional. Then for every $d$ the set $C$ contains a $d$-simplex. Let $W$ be the affine span of that simplex; the simplex has nonempty interior in $W$. The orthogonal projection onto $W$ is nonexpansive, so Lemma~\ref{lem-transfer} gives $\Lambda_{\HH}(C)\ge\Lambda_{\HH}(W)=\Lambda_{\HH}(\ell_2^d)$. Taking $d=(m-1)b$ in~\eqref{eq-hilbert-lower} and letting $m\to\infty$, we obtain $\Lambda_{\HH}(C)\ge\sqrt{8e}$. \end{proof}

The finite-dimensional values $\Lambda_{\HH}(\ell_2^d)$ remain unknown. By Lemma~10 in~\cite{PY}, $\Lambda_{\HH}(\ell_2^d)\ge 2\sqrt{d}/(1+\sqrt{d})$. 
The lower bound~\eqref{eq-hilbert-lower} is stronger for large $d$, but not for small ones. Presumably, neither bound is sharp. 

\section{Compact convex sets}\label{sec-compact}

Recall that $\KK(C)$ consists of nonempty norm-compact convex subsets of $C$, and $\Lambda_{\KK}(C)$ is its absolute Lipschitz retract constant. 
The proofs of Theorems~\ref{thm-banach} and~\ref{thm-hilbert} do not provide upper bounds for $\Lambda_{\KK}$. Indeed, the hulls $K_x(t)$ of Section~\ref{sec-banachupper} need not be compact, and the values $F(x)$ constructed in the proof of (iii)$\Rightarrow$(i) in Proposition~\ref{prop-tree} need not be compact either, even
if the values of $f$ are. 

For a separable closed convex set $C$ in a Banach space, an upper bound on $\Lambda_{\KK}(C)$ can be obtained by a discrete version of the construction in Section~\ref{sec-banachupper}. 

\begin{theorem}\label{thm-compact-sep}
If $C$ is separable, then $\Lambda_{\KK}(C)\le4(e+\sqrt e-1)<14$.
\end{theorem}

\begin{proof}
Put $Y=\KK(C)$. Hausdorff limits of compact sets are compact, so $Y$ is a closed subset of the complete space $\HH(C)$ and hence complete. It is separable, since polytopes with vertices in a countable dense subset of $C$ are dense in $Y$. Embed $Y$ isometrically in $\ell_\infty$. Since maps into $\ell_\infty$ extend coordinatewise with the same Lipschitz constant, it suffices to construct a retraction of $\ell_\infty$ onto $Y$ with Lipschitz constant $4(e+\sqrt e-1)$.

Fix a dense sequence $(A_j)_{j\ge1}$ in $Y\subset \ell_\infty$. Define 
$a(t)=2e^{-t+1/2}-1$ and $b(t)=2e^{t+1/2}-1$ for $0\le t\le 1/2$. For $x\in \ell_\infty\setminus Y$ write $\delta_x=\dist(x,Y)>0$. For $0\le t<1/2$ let
\begin{equation}\label{eq-define-n-K} \begin{split}
n_x(t) & =\min\{j: \|x-A_j\|_\infty\le a(t)\delta_x\}, \\ 
K_x(t) & =\operatorname{conv}\bigcup\{A_j:j\le n_x(t),\ \|x-A_j\|_\infty\le b(t)\delta_x\}.
\end{split}\end{equation}
Since $a(t)>1$, the index $n_x(t)$ exists. Since $b(t)\ge a(t)$, we have $A_{n_x(t)} \subset K_x(t)$. Each $K_x(t)$ is compact, being the convex hull of a finite union of compact sets. As $t$ increases, $a(t)$ decreases and $b(t)$ increases, so $n_x(t)$ and $K_x(t)$ increase. In particular $A_{n_x(0)}\subset K_x(t)$, and each set $A_j$ in the union defining $K_x(t)$ satisfies $\dH(A_j,A_{n_x(0)})\le(a(0)+b(1/2))\delta_x$.

Let $R$ be the identity on $Y$. For $x\in \ell_\infty\setminus Y$ define $R(x)$ by
\[
 h_{R(x)}(\xi)= 2 \int_0^{1/2} h_{K_x(t)}(\xi)\,dt\qquad(\xi\in B_{X^*}).
\]
As in Section~\ref{sec-banachupper}, for each $\xi$ the integrand is increasing in $t$ with oscillation at most $(a(0)+b(1/2))\delta_x$, so the Riemann sums converge uniformly in $\xi$. Each Riemann sum is the support function of a Minkowski average of hulls, which lies in $Y$. Since $K\mapsto h_K$ is an isometry and $Y$ is complete, $R(x)\in Y$.  It remains to prove the Lipschitz property of $R$.

For $x,y\notin Y$ let $d_0=\|x-y\|_\infty$ and $s=-\log(1-d_0/\delta_x)$. We think of $y$ as approaching $x$, and so assume that $d_0$ is small enough to imply $s<1/2$. For $0\le t<1/2 - s$,
\begin{equation}\label{eq-a-b-delta} \begin{split}
a(t+s)\delta_x+d_0 &= (a(t)+1) e^{-s}\delta_x -\delta_x + d_0 = a(t)(\delta_x-d_0) \le a(t)\delta_y \\ 
b(t+s)\delta_x &= (b(t)+1) e^s\delta_x -\delta_x \ge  b(t)\delta_y + d_0,
\end{split}\end{equation}
where we used $e^{-s} = 1 - d_0/\delta_x$ and $e^s\ge1+d_0/\delta_x$. Recalling~\eqref{eq-define-n-K} and using the first part of~\eqref{eq-a-b-delta}, we get $n_y(t)\le n_x(t+s)$, and then the second part gives $K_y(t)\subset K_x(t+s)$. 
Using the inequality $h_{K_y(t)} \le h_{K_x(t+s)}$ and omitting the argument $\xi\in B_{X^*}$, we obtain 
\[
 \frac{1}{2} \bigl(h_{R(y)} -h_{R(x)} \bigr)
 \le\int_{1/2-s}^{1/2} h_{K_y(t)}\,dt - \int_0^s h_{K_x(t)}\,dt 
 \le s\bigl(b(1/2)\delta_y + d_0 + a(0)\delta_x\bigr),
\]
since $A_{n_x(0)}\subset K_x(t)$ for all $t$, and for every set $A_j$ in the union defining $K_y(t)$ the triangle inequality gives
\[
 \dH(A_j,A_{n_x(0)})\le\|A_j-y\|_\infty+\|y-x\|_\infty+\|x-A_{n_x(0)}\|_\infty\le b(1/2)\delta_y+d_0+a(0)\delta_x .
\]
As $y\to x$ we have $\delta_y\to\delta_x$ and $s/d_0 \to 1/\delta_x$. Interchanging $x$ and $y$, we obtain
\[
 \limsup_{y\to x}\frac{\dH(R(x),R(y))}{\|x-y\|_\infty}\le 2(a(0)+b(1/2))=4(e+\sqrt e-1).
\]
For $A\in Y$ and $y\notin Y$, each set in the union defining $K_y(t)$ is within Hausdorff distance $b(1/2)\delta_y + \|y-A\|_\infty \le 2e\,\|y-A\|_\infty$ of $A$. As at the end of Section~\ref{sec-banachupper}, the same bound holds for $K_y(t)$, and hence for $R(y)$. Thus $R$ is continuous, and its pointwise Lipschitz constant is at most $4(e+\sqrt e-1)$ everywhere. The conclusion follows. 
\end{proof}

For $\KK(\ell_2)$ the polytopes of Section~\ref{sec-hilbertexample} give a lower bound. Indeed, the proof of Lemma~\ref{lem-transfer} with $C=\ell_2$ and $W=\ell_2^n$ applies to $\KK(\ell_2)$, since orthogonal projection preserves compactness and $\KK(\ell_2^n)=\HH(\ell_2^n)$. Together with Theorem~\ref{thm-compact-sep} this gives
\[
 \sqrt{8e}\le\Lambda_{\KK}(\ell_2)\le4(e+\sqrt e-1).
\]
The exact value of $\Lambda_{\KK}(\ell_2)$ remains open.

Separability cannot be dropped in Theorem~\ref{thm-compact-sep}, even for bounded $C$. 

\begin{proposition}\label{prop-compact-nonsep}
There is a Banach space $Z$ such that $\Lambda_{\KK}(Z)=\Lambda_{\KK}(B_Z)=\infty$, where $B_Z$ is the closed unit ball of $Z$.
\end{proposition}

\begin{proof}
We use the space $Z$ constructed by Benyamini \cite{Benyamini} and studied by Kalton \cite{Kalton}. For a bounded real sequence $v=(v(k))_{k\ge1}$ and $n\ge1$ put
\[
 \|v\|_n=\max\Bigl\{\frac1n\sup_k|v(k)|,\ \limsup_{k\to\infty}|v(k)|\Bigr\}.
\]
The space $Z$ consists of the sequences $y=(y_n)_{n\ge1}$ of bounded real sequences with $\|y_n\|_n\to0$, normed by $\|y\|=\sup_n\|y_n\|_n$. By \cite[Theorem~4.5]{Kalton} there is no uniformly continuous retraction of $B_{Z^{**}}$ onto $B_Z$, and none of $Z^{**}$ onto $Z$. In particular, there are no Lipschitz ones.

We regard the elements of $Z$ as real functions of the pair $(n,k)$, and write $u\le w$, $|u|$ and $u\vee w$ for the pointwise order, absolute value and maximum. These operations preserve $Z$. Two properties of the norm follow from the corresponding properties of $\sup$ and $\limsup$:
\begin{enumerate}
 \item[(a)] if $|u|\le|w|$, then $\|u\|\le\|w\|$;
 \item[(b)] if $u,w\ge0$, then $\|u\vee w\|=\max\{\|u\|,\|w\|\}$.
\end{enumerate}

For a nonempty finite set $F\subset Z$ let $\sigma(F)$ be the pointwise maximum of its elements. Let $F,G\subset Z$ be nonempty and finite, and put $\delta=\dH(F,G)$. Let $w$ be the pointwise maximum of $|f-g|$ over all pairs $(f,g)\in F\times G$ with $\|f-g\|\le\delta$. By (a) and (b), $\|w\|\le\delta$. At a point $(n,k)$, choose $f\in F$ with $f(n,k)=\sigma(F)(n,k)$, and then $g\in G$ with $\|f-g\|\le\delta$. Since $g(n,k)\le\sigma(G)(n,k)$,
\[
 \sigma(F)(n,k)-\sigma(G)(n,k)\le f(n,k)-g(n,k)\le w(n,k).
\]
By symmetry $|\sigma(F)-\sigma(G)|\le w$, and (a) gives $\|\sigma(F)-\sigma(G)\|\le\delta$. Thus $\sigma$ is $1$-Lipschitz for the Hausdorff distance. Since finite sets are dense among nonempty compact sets and $Z$ is complete, $\sigma$ extends to a $1$-Lipschitz map from the nonempty compact subsets of $Z$ to $Z$, and $\sigma(\{z\})=z$. Moreover, $|\sigma(F)|$ is at most the pointwise maximum of $|f|$, $f\in F$, so (a) and (b) show that $\sigma$ maps compact subsets of $B_Z$ into $B_Z$.

If $\KK(Z)$ were an absolute $L$-Lipschitz retract, the isometry $z\mapsto\{z\}$ of $Z$ into $\KK(Z)$ would extend to an $L$-Lipschitz map $E\colon Z^{**}\to\KK(Z)$, and $\sigma\circ E$ would be a Lipschitz retraction of $Z^{**}$ onto $Z$. The same argument with $B_Z$, $B_{Z^{**}}$ and $\KK(B_Z)$ in place of $Z$, $Z^{**}$ and $\KK(Z)$ shows that $\Lambda_{\KK}(B_Z)=\infty$.
\end{proof}

\section*{AI use disclosure}

The author used ChatGPT by OpenAI and Claude by Anthropic to test and generate ideas, carry out computations, and search for references. The final version of the text was written by the author, who is responsible for its correctness.

\bibliographystyle{plain}
\bibliography{references}

\end{document}